\documentclass[12pt]{amsart}
\usepackage{amsfonts}
\usepackage{amsfonts,amssymb,amsmath,amsthm}
\usepackage{url}
\usepackage{enumerate}
\usepackage[all]{xy}
\usepackage[colorlinks, citecolor=red, backref=page]{hyperref}
\newtheorem{thrm}{Theorem}[section]

\newtheorem{prop}[thrm]{Proposition}

\theoremstyle{definition}
\newtheorem{definition}[thrm]{Definition}
\newtheorem{remark}[thrm]{Remark}

\numberwithin{equation}{section}

\usepackage{setspace}

\newcommand{\dmph}[1]{}
\newcommand{\pinf}{{\infty}}
\newcommand{\ep}{\varepsilon}

\newcommand{\NN}{\mathbb{N}}

\newcommand{\cE}{\mathcal{E}}

\newcommand{\cm}{\mathcal{M}}

\newcommand{\al}{\alpha}
\newcommand{\del}{\delta}

\newcommand{\set}[1]{\left\{#1\right\}}
\newcommand{\pat}[1]{\left(#1\right)}
\newcommand{\cat}[1]{\left|#1\right|}

\newcommand{\nii}{_{n=1}^\pinf}

\newcommand{\diam}{\mathrm{diam}}

\title[Uniform Separation Property]
      {Uniform separation property implies asymptotic $h$-expansivenss}

\author[Peng Sun and Wenda Zhang]{}

\thanks{Wenda Zhang is supported by the Natural Science Foundation of Chongqing, China, with grant No. CSTB2025NSCQ-GPX0875.}


 \email{sunpeng@cufe.edu.cn\\wendazhang951@aliyun.com
}

\begin{document}

\maketitle\

\centerline{\scshape Peng Sun}
\medskip
{\footnotesize
 \centerline{China Economics and Management Academy}
   \centerline{Central University of Finance and Economics}
   \centerline{Beijing 100081, China}
} 

\bigskip

\centerline{\scshape Wenda Zhang}
\medskip
{\footnotesize
 \centerline{College of Mathematics and Statistics}
   \centerline{Chongqing Jiaotong University}
   \centerline{Chongqing 400074,China}
} 

\bigskip

\begin{abstract}
    The \emph{uniform separation property} has been introduced by
    Pfister and Sullivan and proved to be implied by the asymptotic $h$-expansiveness
   \cite{PS}. In this article we show that it also implies the
   asymptotic $h$-expansiveness. Hence the two properties are actually equivalent.
\end{abstract}


\setstretch{1.2}

\section{introduction}

The \emph{uniform separation property} has been introduced by Charles-\'Emile Pfister and William G. Sullivan in \cite{PS}.
It has appeared together with their $g$-almost product property to extend previous results on the topological entropy of saturated sets.
In \cite{ZC13}, Zhou and Chen have
split the historic set into different level sets and described their sizes by their
topological pressure, provided the system has both the uniform separation property and the
$g$-almost product property.
In \cite{Tian2, Txt}, Tian has done various multifractal analysis for systems
with both the two properties, describing their sizes by topological pressure
or topological entropy carried by the sets.
See also \cite{Fer} by Ferreira.
In \cite{Ren1} and \cite{Ren2},
for dynamical systems of amenable group actions with the uniform separation
property and certain weak specification properties, Ren and his collaborators have established
 the variational principles for Bowen topological entropy and the packing
topological entropy on the saturated sets.

In \cite {PS}, the authors have showed that if the system is asymptotically $h$-expansive,
 then it has the uniform separation property. A natural question is whether the  uniform separation property implies asymptotically $h$-expansiveness.
Here we give an affirmative answer to this question.

\dmph{
\begin{thrm}\label{uniform-conv}
If the system $(X, f)$ has the uniform separation property and an infinite minimal factor, then it is asymptotically $h$-expansive.
\end{thrm}

\begin{remark}
In \cite{PS}, under the conditions of uniform separation property and entropy density of ergodic measures, the authors showed that the entropy map is upper semi-continuous. As asymptotically $h$-expansive implies the upper semi-continuity, so our result drops the assumption of entropy density of ergodic measures.
\end{remark}

}

\begin{thrm}\label{mainthm}
Let $(X,f)$ be a dynamical system with the uniform separation property. Then
$(X,f)$ is asymptotically $h$-expansive.
The two properties are actually equivalent.
\end{thrm}

\section{Preliminaries}
Let $f$ be a continuous map on a compact metric space $(X,d)$.
Denote by $\NN$ the set of nonnegative integers and
$$\NN_n:=\set{0,1,\cdots, n-1}.$$
For a set $A$, denote by $|A|$ the cardinality of $A$.

\begin{definition}
For $n\in\NN$ and $\ep>0$, we say that two point $x,y$
are \emph{$(n,\ep)$-separated} if there is $k\in\NN_n$
with $d\pat{f^k(x), f^k(y)}>\ep$.
We say the a subset $E$ is \emph{$(n,\ep)$-separated} if any
pair of distinct points in $E$ are $(n,\ep)$-separated.
\end{definition}

\begin{definition}
For $\del>0$, $n\in\NN$ and $\ep>0$, we say that two point $x,y$
are \emph{$(\del,n,\ep)$-separated} if
$$\cat{\set{k\in\NN_n: d\pat{f^k(x), f^k(y)}>\ep}}>\delta n.$$
We say the a subset $E$ is \emph{$(\del,n,\ep)$-separated} if any
pair of distinct points in $E$ are $(\del,n,\ep)$-separated.
\end{definition}

By definition, a subset that is $(\del, n, \ep)$-separated for some $\delta>0$ must
also be $(n,\ep)$-separated.

For each $x\in X$, denote by $\delta_x$ the Dirac measure at $x$.
For $n\in\NN$, denote by
$$\cE(x,n):=\frac1n\sum_{k=0}^{n-1}\delta_{f^k(x)}$$
the \emph{empirical measure} (of order $n$) of $x\in X$.
Denote by $\cm(X)$ the space of Borel probability measures on $X$.
Denote by $\cm_f(X)$ and $\cm_f^e(X)$
the set of invariant measures and
set of ergodic measures for $(X,f)$, respectively.
For $F\subset\cm(X)$, denote
$$X_{n, F}:=\set{x\in X: \cE(x,n)\in F}.$$

\begin{definition}[{\cite[Definition 3.1]{PS}}]
We say that $(X,f)$ has the \emph{uniform separation property}
if the following holds:
For any $\eta>0$, there exists $\del^*>0$ and $\epsilon^*>0$
such that for every $\mu\in\cm_f^e(X)$
and any neighborhood $F$ of $\mu$ in $\mathcal{M}(X)$,
there exists $n^*_{F, \mu, \eta}$ such that for each $n\geq n^*_{F, \mu, \eta}$,
there is a
$(\del^*,n,\epsilon^*)$-separated subset
$\Gamma$ of $X_{n,F}$ such that
$$|\Gamma|
\geq e^{n\left(h_{\mu}(f)-\eta\right)}.$$
\end{definition}

\begin{prop}[{\cite[Remark after Definition 3.1]{PS}}]\label{pr_finent}
If $(X,f)$ has the uniform separation property, then $h_{top}(f)<\infty$.
\end{prop}

\begin{definition}\label{defexp}
For $\ep>0$ and $x\in X$, denote
$$\Gamma_\ep(x):=\Bigl\{y\in X:
d\bigl(f^n(x),f^n(y)\bigr)<\ep\text{ for every }n\in\NN\Bigr\}.$$
and
$$h^*(f,\ep):=\sup\Bigl\{h\bigl(\Gamma_\ep(x),f\bigr):x\in X\Bigr\}.$$
We say that $(X,f)$ is \emph{asymptotically $h$-expansive} if
$$\lim_{\ep\to 0}h^*(f,\ep)=0.$$
\end{definition}

In \cite{Down}, the authors have introduced the
\emph{entropy structure}
to study symbolic extensions.
In particular, they have obtained an equivalent condition,
characterized by
an entropy structure,
for a system
to be asymptotically $h$-expansive.

We say that a sequence $\{P_{k}\}$ of partitions  of $X$ is
\emph{refining} if the diameter
of $P_{k}$ goes to zero with $k$
and for each $k$ the partition $P_{k+1}$ refines $P_{k}$.
We say that the partitions
have \emph{small boundaries}
if their boundaries have measure zero for all $\mu\in\mathcal{M}_{f}(X)$.
The following theorem is essentially a collection of results of
Kulesza, Lindenstrauss and Weiss.

\begin{thrm}[{\cite[Theorem 7.6]{Down}}]\label{th_sbp}
Each of the following conditions is sufficient to guarantee that
a system $(X,f)$ has a refining sequence of small boundary partitions.
\begin{enumerate}
\item $X$ is zero dimensional.
\item $X$ is finite dimensional  and the periodic point set of $f$ is zero dimensional.
\item\label{it_sbp3} $(X,f)$ has an infinite minimal factor and $h_{top}(f)<\infty$.
\end{enumerate}
\end{thrm}

\begin{definition}[{\cite[Definition 5.2]{Down}}]\label{def_es}
An \emph{entropy structure} for $(X,f)$ is a sequence  of functions
$\mathcal{H}=\{h_{k}\}$ defined on $\mathcal{M}_{f}(X)$ in one of two ways.
\begin{enumerate}
\item\label{it_es} Suppose $P_{k}$ is a refining sequence of finite Borel partitions
with small boundaries.
Define $\mathcal{H}$ by setting $h_{k}: \mu\mapsto h_{\mu}(f, P_{k})$.
\item\label{it_es2} Suppose $(Y,g)$ is an aperiodic minimal zero entropy system,
$\nu\in\mathcal{M}_{g}(Y)$, and $(X\times Y, f\times g)$ is the product system.
Define $\mathcal{H}$ by first choosing an entropy structure
$\mathcal{H}'=\{h'_{k}\}$ for $(X\times Y, f\times g)$ defined as in \eqref{it_es},
and then setting $h_{k}=h'_{k}(\mu\times\nu)$.
\end{enumerate}
\end{definition}



\begin{thrm}[{cf. \cite[Theorem 8.6]{Down}}]
\label{th_aee}
Let $\mathcal{H}=\{h_{k}\}$ be an entropy structure for $(X,f)$.
Then $(X,f)$ is asymptotically $h$-expansive
if and only if $h_{k}$ converges uniformly to $h$.
\end{thrm}

\section{Proof of the Main Result}

\begin{prop}\label{erg-case}
Suppose the system $(X, f)$ has the uniform separation property. For any $\gamma>0$, there exists
$\epsilon^*>0$ such that for any  partition $\alpha$ with diameter smaller than $\epsilon^*$
and any $\mu\in\mathcal{M}^{e}_{f}(X)$,
we have $$h_{\mu}(f, \alpha)\geq h_{\mu}(f)-\gamma.$$
\end{prop}
\begin{proof}
By the uniform separation property, for any $\gamma>0$, there exist $\epsilon^*>0$, such that
for any ergodic measure $\mu\in\mathcal{M}^{e}_{f}(X)$ and any neighborhood
$F\subseteq\mathcal{M}(X)$ of $\mu$, there exists $n^{*}_F$
such that for any $n\geq n_F^{*}$, there exists an $(n, \epsilon^{*})$-separated subset
$\Gamma$ of $X_{n, F}$ with
$$
|\Gamma|\geq e^{n(h_{\mu}(f)-\gamma)}.
$$

Given $\mu\in\mathcal{M}^{e}_{f}(X)$, we take a decreasing sequence of convex closed
neighborhoods $\{C_{n}\}\nii$ of $\mu$ such that $\bigcap\limits_{n=1}^\infty C_{n}=\{\mu\}$.
For each $n$, we can find an integer $s_n>n^*_{C_n}$ and an $(s_n, \epsilon^{*})$-separated subset
$\Gamma(C_{n}; s_{n}, \epsilon^{*})$ of $X_{n, F}$ with the maximal cardinality such that
\begin{equation}\label{eq_1}
|\Gamma(C_{n}; s_{n}, \epsilon^{*})|\geq e^{s_n(h_{\mu}(f)-\gamma)}.
\end{equation}

Define $$\nu_n:=\dfrac{1}{|\Gamma(C_{n}; s_{n}, \epsilon^{*})|}
\sum\limits_{x\in\Gamma(C_{n}; s_{n}, \epsilon^{*})}\delta_x\text{ and }
\mu_{{n}}:=\dfrac{1}{s_{n}}\sum\limits_{i=0}^{s_{n}-1}f^{i}_*\nu_n.$$
We have $\mu_n\to\mu$ as $n\to\infty$.

Choose a partition $\alpha=\{A_1,...,A_k\}$ of $X$ such that $\mu(\partial\alpha)=0$
and $\diam(\alpha)<\epsilon^*$. Then each member of
$\bigvee\limits_{i=0}^{s_{n}-1}f^{-i}\alpha$ can contain at most one point of
$\Gamma(C_{n}; s_{n}, \epsilon^{*})$. So there are exactly $|\Gamma(C_{n}; s_{n}, \epsilon^{*})|$
members of $\bigvee\limits_{i=0}^{s_{n}-1}f^{-i}\alpha$ such that each one has
$\nu_{{n}}$-measure $\dfrac{1}{|\Gamma(C_{n}; s_{n}, \epsilon^{*})|}$. Hence
$$H_{\nu_n}\pat{\bigvee\limits_{i=0}^{s_{n}-1}f^{-i}\alpha}=\log |\Gamma(C_{n}; s_{n}, \epsilon^{*})|.$$

Fix an integer $q>1$. For  $s_{n}>q$, write $s_{n}=tq+l, 0\leq l<q$. For each $0\leq j\leq q-1$, set $$S_j=\{0,1,...,j-1,(t-1)q+j,...,s_{n}-1\},$$ then
$$\bigvee\limits_{i=0}^{s_{n}-1}f^{-i}\alpha=\bigvee\limits_{r=0}^{t-2}f^{-(rq+j)}
\pat{\bigvee\limits_{i=0}^{q-1}f^{-i}\alpha}\vee\pat{\bigvee\limits_{m\in S_j}f^{-m}\alpha}.$$
Therefore,
$$\begin{aligned}
\log |\Gamma(C_{n}; s_{n}, \epsilon^{*})|&=H_{\nu_n}\pat{\bigvee\limits_{i=0}^{s_{n}-1}f^{-i}\alpha}\\
&\leq \sum\limits_{r=0}^{t-2}H_{\nu_n}\pat{f^{-(rq+j)}\left(\bigvee\limits_{i=0}^{q-1}f^{-i}\alpha\right)}+\sum\limits_{m\in S_j}H_{\nu_n}(f^{-m}\alpha)\\
&\leq \sum\limits_{r=0}^{t-2}H_{f^{rq+j}_{*}\nu_n}\pat{\bigvee\limits_{i=0}^{q-1}f^{-i}\alpha}+2q\log k,
\end{aligned}$$
Add up all these inequalities over $j$ from $0$ to $q-1$, we have
$$q\log |\Gamma(C_{n}; s_{n}, \epsilon^{*})|\leq \sum\limits_{r=0}^{t-2}
\sum\limits_{j=0}^{q-1}H_{f^{rq+j}_*\nu_n}\pat{\bigvee\limits_{i=0}^{q-1}f^{-i}\alpha}+2q^2\log k.$$\
It follows that
\begin{align}\dfrac{q}{s_{n}}\log|\Gamma(C_{n}; s_{n}, \epsilon^{*})|
&\leq\frac{1}{s_{n}}\sum\limits_{j=0}^{s_{n}-1}H_{f^j_*\nu_n}
\pat{\bigvee\limits_{i=0}^{q-1}f^{-i}\alpha}+\dfrac{2q^2\log k}{s_n},\notag\\
&= H_{\mu_n}\pat{\bigvee\limits_{i=0}^{q-1}f^{-i}\alpha}+\dfrac{2q^2\log k}{s_n}.
\label{eq_H}
\end{align}
As $\mu(\partial\al)=0$, we have
$$H_{\mu_n}\pat{\bigvee\limits_{i=0}^{q-1}f^{-i}\alpha}\to H_{\mu}\pat{\bigvee\limits_{i=0}^{q-1}f^{-i}\alpha}$$
Take upper limits of both sides of \eqref{eq_H} and we have
\begin{equation}\label{eq_2}
\limsup\limits_{n\to\infty}\frac{1}{s_n}\log|\Gamma(C_{n}; s_{n}, \epsilon^{*})|\leq h_{\mu}(f,\alpha).
\end{equation}
Combining \eqref{eq_1} and \eqref{eq_2}, we obtain the desired result
$$h_{\mu}(f,\alpha)\geq h_{\mu}(f)-\gamma.$$

\end{proof}

By virtue of the ergodic decomposition theorem, we extend the above results on metric entropy to invariant measures.

\begin{prop}\label{pr_inv}
Suppose the system $(X, f)$ has the uniform separation property.
For any $\gamma>0$, there exists an $\epsilon^*>0$ such that for any  partition
$\alpha$ with diameter smaller than $\epsilon^*$ and any $\mu\in\mathcal{M}_{f}(X)$,
we have
$$h_{\mu}(f, \alpha)\geq h_{\mu}(f)-\gamma.$$
\end{prop}

\begin{proof}
By Proposition \ref{erg-case}, we only need to show the case that $\mu$ is non-ergodic invariant measure.

Let $\mu=\int_{\mathcal{M}^{e}_{f}(X)}\nu d\tau(\nu)$ be the unique decomposition
into ergodic measures, where $\tau$ is a probability measure on the Borel subsets of
$\mathcal{M}_{f}(X)$ and $\tau(\mathcal{M}^{e}_{f}(X))=1$.
For any partition $\alpha$ of $X$, we have
\begin{equation}\label{erg-decp}
h_{\mu}(f,\alpha)=\int_{\mathcal{M}^{e}_{f}(X)}h_{\nu}(f,\alpha) d\tau(\nu).
\end{equation}

By Proposition \ref{erg-case}, for any $\gamma>0$, there exists an $\epsilon^*>0$
such that for any  partition $\alpha$ with $\diam(\alpha)<\epsilon^*$ and any
$\nu\in\mathcal{M}^{e}_{f}(X)$, we have
\begin{equation}\label{erg-res}
h_{\nu}(f, \alpha)\geq h_{\nu}(f)-\gamma.
\end{equation}
Combine \eqref{erg-decp} and \eqref{erg-res} and we have
\begin{align*}
h_{\mu}(f,\alpha)
&=\int_{\mathcal{M}^{e}_{f}(X)}h_{\nu}(f,\alpha) d\tau(\nu)\notag\\
&\geq\int_{\mathcal{M}^{e}_{f}(X)}(h_{\nu}(f)-\gamma) d\tau(\nu)
\notag\\
&=\int_{\mathcal{M}^{e}_{f}(X)}h_{\nu}(f) d\tau(\nu)-\gamma\notag\\
&=h_{\mu}(f)-\gamma.
\end{align*}

\end{proof}

\begin{proof}
[{Proof of Theorem \ref{mainthm}}]

Let $X$ be a compact metric space and $f:X\to X$ be a continuous map such that
$(X, f)$ has the uniform separation property.
By Proposition \ref{pr_finent}, $h_{top}(f)<\infty$.
\dmph{
By Theorem \ref{th_sbp} \eqref{it_sbp3}, either the system $(X,f)$ admits
a refining sequence $\{P_k\}$ of small boundaries and we can obtain an entropy
structure $h_k:\mu\mapsto h_\mu(f, P_k)$, or we can find an aperiodic minimal zero
entropy system and define the entropy structure $\{h_k\}$ according to
Definition \ref{def_es} \eqref{it_es2}.
}

Let $Y$ be a unit circle
and $R_\al$ be an irrational rotation. Define $Z:=X\times Y$ and $g:=f\times R_\al$.
Then $(Z,g)$ is also a dynamical system satisfying the uniform separation property
and $h_{top}(g)<\infty$.
By Theorem \ref{th_sbp} \eqref{it_sbp3}, the system $(Z,g)$ admits a refining sequence
$\{P_k\}$ of small boundaries.

By Proposition \ref{pr_inv}, for any $\eta>0$, there exists $\epsilon^{*}>0$,
such that for any $\mu\in\mathcal{M}_{g}(Z)$ and any $\alpha=\{A_1,...,A_k\}$
with $\diam(\alpha)<\epsilon^*$,
we have
$$h_{\mu}(g)-\eta\leq h_{\mu}(g,\alpha).$$
Take a positive integer $K$ large enough, such that for any $k\geq K$,
the diameter of the partition $P_{k}$ is less than $\epsilon^{*}$.
Then
$$ h_{\mu}(g)-\eta\leq h_{k}(\mu):=h_{\mu}(g, P_{k})\leq h_{\mu}(g).$$
That is to say for any $\eta>0$,  there exists a positive integer $K$,
such that for any $k\geq K$,
$$| h_{k}(\mu)-h_{\mu}(g)|\leq \eta.$$
Hence $\{h_k\}$ converges to $h_\mu(g)$ uniformly.
By Theorem \ref{th_aee},
$(Z,g)$ is asymptotically $h$-expansive.
So is $(X,f)$.
\end{proof}

\end{document}